\documentclass[reqno]{amsart}
\usepackage{amsmath,amsthm,amssymb}
\usepackage{cite}
\usepackage[hidelinks,bookmarksnumbered=true,bookmarksopen=true,
  bookmarksopenlevel=1]{hyperref}
\hypersetup{pdftitle={No group variety is inherently nonfinitely based},
  pdfauthor={},pdfsubject={Varieties of groups and the finite basis problem},
  pdfkeywords={group variety, finite basis problem, inherent nonfinite
  basability, locally finite group, restricted Burnside problem}}

\theoremstyle{plain}
\newtheorem{theorem}{Theorem}[section]
\newtheorem{lemma}[theorem]{Lemma}
\newtheorem{corollary}[theorem]{Corollary}
\newtheorem{proposition}[theorem]{Proposition}
\newtheorem{problem}[theorem]{Problem}
\newtheorem{conjecture}[theorem]{Conjecture}

\theoremstyle{definition}
\newtheorem{remark}[theorem]{Remark}

\newcommand{\gp}[1]{\langle #1\rangle}
\newcommand{\R}{\mathcal R}
\newcommand{\V}{\mathcal V}
\newcommand{\Fp}{\mathbb F_p}

\newcommand{\btu}{\mathbf b}
\newcommand{\ptu}{\mathbf p}
\newcommand{\cl}{\operatorname{cl}}
\newcommand{\supp}{\operatorname{supp}}
\newcommand{\spn}{\operatorname{span}}
\newcommand{\Fit}{\operatorname{Fit}}
\newcommand{\Sec}[1]{Section~\ref{#1}}
\newcommand{\Thm}[1]{Theorem~\ref{#1}}
\newcommand{\Lem}[1]{Lemma~\ref{#1}}
\newcommand{\Prop}[1]{Proposition~\ref{#1}}
\newcommand{\Cor}[1]{Corollary~\ref{#1}}
\newcommand{\imply}[2]{\textup{(#1)}\,$\Rightarrow$\,\textup{(#2)}.}
\allowdisplaybreaks[1]
\begin{document}
\lefthyphenmin=2 \righthyphenmin=3
\title{No group variety is inherently nonfinitely based}

\author{Miaomiao Ren}
\address{School of Mathematics, Northwest University, Xi'an, 710127, Shaanxi, P.R. China}
\email{miaomiaoren@yeah.net}

\author{Mengya Yue}
\address{School of Mathematics, Northwest University, Xi'an, 710127, Shaanxi, P.R. China}
\email{myayue@yeah.net}


\begin{abstract}
We prove M.~V.~Sapir's conjecture that no group variety is inherently
nonfinitely based. More precisely, we show that, for each positive
integer \(d\), the variety \(\R_d\) of all locally finite groups of
exponent dividing \(d\) is finitely based. We also give an algorithm
which, given \(d\), produces a finite equational basis for \(\R_d\)
and a positive integer \(r(d)\) such that every infinite finitely
generated group of exponent dividing \(d\) contains an infinite
subgroup generated by at most \(r(d)\) elements.
\end{abstract}

\maketitle

\section{Background and motivation}\label{intro}

\subsection{Inherent nonfinite basability}
A variety is \emph{finitely based} if it can be defined by a finite
set of identities. It is \emph{locally finite} if all its finitely
generated members are finite. A locally finite variety is said to be
\emph{inherently nonfinitely based} (INFB) if every locally finite
variety containing it is nonfinitely based. An algebra is INFB if
the variety it generates is INFB.

Freese, McNulty, and Nation~\cite[Problem~2]{fmn} asked the
following question.

\begin{problem}\label{problem:group}
Does there exist an inherently nonfinitely based group?
\end{problem}

Clearly, the existence of such a group implies the existence of an
INFB variety of groups. Conversely, every variety is generated by
its relatively free algebra of countably infinite rank. Hence
Problem~\ref{problem:group} is equivalent to asking whether there
exists an INFB variety of groups.

\subsection{Locally finite varieties of groups}
Throughout the paper we consider groups in the language consisting
of multiplication, inversion, and the identity element. Equational
bases for varieties of groups are taken relative to the group axioms.
For a positive integer \(d\), a group \(G\) is said to be
of \emph{exponent dividing \(d\)} if \(g^d=1\) for every \(g\in G\).
Put
\[
 \R_d=\{G\mid G\text{ is a locally finite group and }G\models x^d\approx1\}.
\]
As a consequence of the positive solution of the restricted Burnside
problem, \(\R_d\) is a variety. We recall the proof of this fact in
\Sec{reduction}.

Let \(\V\) be an arbitrary locally finite variety of groups. The
relatively free group \(F\) of rank one in \(\V\) is a finite cyclic
group. Put \(d=|F|\). For each \(G\in\V\) and each \(g\in G\), the
mapping that sends the free generator of \(F\) to \(g\) extends to
a homomorphism of \(F\) into \(G\). Consequently, \(g^d=1\) and
\(\V\subseteq\R_d\). Thus \(\R_d\) is the largest locally finite
variety of groups satisfying the identity \(x^d\approx1\).

The finite basis problem for the varieties \(\R_d\) has been studied
by several authors. Endimioni~\cite{endimioni} proved that \(\R_5\)
is finitely based. Subsequently, Zel'manov~\cite{additional} proved
that \(\R_p\) is finitely based for every prime \(p>3\)
(see also~\cite[p.~279]{gk} and~\cite[pp.~266--267]{vz}).
Gupta and Krasilnikov~\cite[Problem~4]{gk} raised the following
problem, drawing particular attention to the case \(d=p^e\), where
\(p\) is a prime and \(e>1\).

\begin{problem}\label{problem:basis}
Is the variety \(\R_d\) finitely based for every composite integer \(d\)?
\end{problem}

In his monograph on combinatorial algebra, Sapir~\cite[Section~5.9.9]{sapir}
observed that no locally finite variety of groups of prime exponent
is INFB and put forward the following conjecture.

\begin{conjecture}[Sapir]\label{conj:sapir}
No group variety is inherently nonfinitely based.
\end{conjecture}

To see the connection between Problem~\ref{problem:basis} and
Conjecture~\ref{conj:sapir}, suppose first that \(\R_d\) is finitely
based for every positive integer \(d\). As we have just seen, every
locally finite variety of groups is contained in some \(\R_d\) and
hence cannot be INFB. Conversely, suppose that
Conjecture~\ref{conj:sapir} holds. For each \(d\) there exists a
finitely based locally finite variety \(\mathcal U\) containing
\(\R_d\). It follows from the definition of \(\R_d\) that
\[
             \R_d=\{G\in\mathcal U\mid G\models x^d\approx1\}.
\]
Adjoining the identity \(x^d\approx1\) to a finite equational basis
of \(\mathcal U\), we obtain a finite equational basis of \(\R_d\).

\subsection{Main results}
In this paper we give an affirmative answer to
Problem~\ref{problem:basis}. More precisely, we prove the following
result.

\begin{theorem}\label{main}
For every positive integer \(d\), the variety \(\R_d\) of all locally
finite groups of exponent dividing \(d\) is finitely based. Moreover,
there is an algorithm which, given \(d\), produces a finite equational
basis for \(\R_d\).
\end{theorem}

In view of the preceding discussion, we immediately obtain the
following corollary, which establishes Conjecture~\ref{conj:sapir}
and gives a negative answer to Problem~\ref{problem:group}.

\begin{corollary}\label{sap}
No group variety is inherently nonfinitely based.
\end{corollary}

In order to prove \Thm{main}, we consider the following question.
Given a positive integer \(d\), does there exist a positive integer
\(m\) such that a group of exponent dividing \(d\) is locally finite
whenever each of its subgroups generated by at most \(m\) elements
is finite?

In what follows, by an \(m\)-generator group we mean a group
generated by at most \(m\) elements. For an infinite finitely
generated group \(S\), put
\[
       r(S)=\min\{|X|\mid X\subseteq S,\ |\gp X|=\infty\}.
\]
Our second main result gives an affirmative answer to the above
question.

\begin{theorem}\label{detect}
For each positive integer \(d\), there exists a positive integer
\(r(d)\) such that \(r(S)\le r(d)\) for every infinite finitely
generated group \(S\) of exponent dividing \(d\). Moreover, the
function \(r\) can be chosen to be computable.
\end{theorem}

Indeed, if a group \(G\) of exponent dividing \(d\) is not locally
finite, then \(G\) contains an infinite finitely generated subgroup \(S\).
By \Thm{detect}, some \(r(d)\)-generator subgroup of \(S\), and hence
of \(G\), is infinite.

The restricted Burnside theorem bounds the orders of the finite
\(m\)-generator groups of exponent dividing \(d\) in terms of
\(m\) and \(d\). In \Thm{detect} we bound the number of generators
needed to witness infinitude in terms of \(d\) alone. For instance,
when \(d=8\), the theorem leaves open whether there exists an
infinite finitely generated group of exponent eight.

\subsection{Organization of the paper}
In \Sec{reduction} we show that it suffices to prove \Thm{detect}
for simple groups. We first treat the case of a prime power
\(q=p^e\). The main step is \Thm{strong}, which asserts that every
nontrivial normal subgroup of a locally finite group of exponent
dividing \(q\) contains a strong left \(3\)-Engel element of order
\(p\).

In \Sec{structure} we construct a quotient of the group algebra
and give a criterion for an element to be strong. In \Sec{tuples}
we choose a commutator of maximal weight for a fixed number of
generators and construct a family of commuting word values.
The exponent identity bounds the number of steps in this
construction. We establish three product identities in
\Sec{products} and use them in \Sec{conclusion} to complete the
proof of \Thm{strong}.

In \Sec{primecase} we use the completeness theorem for first-order
logic to obtain a computable bound for prime powers. In \Sec{mixed}
we treat simple groups containing elements of two distinct prime
orders. We prove the main results in \Sec{finish} and conclude
with a remark on the semigroup language.

\section{Identities in a bounded number of variables}\label{reduction}

\subsection{An equational basis for \texorpdfstring{\(\R_d\)}{R(d)}}
By the restricted Burnside theorem, every finite \(m\)-generator
group of exponent dividing \(d\) has order at most \(B(m,d)\),
where \(B\) can be chosen to be computable
\cite{odd,two,upper,vz}. For \(m>1\) we may take the maximum of
\(1\) and the bounds in~\cite{upper} for the divisors of \(d\)
greater than one. For \(m=1\) we may take \(B(1,d)=d\).

Enumerate the multiplication tables of all groups \(H\) of order
at most \(B(m,d)\) and exponent dividing \(d\). Form a direct
product with one copy of \(H\) for each ordered generating tuple
\((h_1,\ldots,h_m)\) of each group on the list. Let \(q_i\) have
coordinate \(h_i\) in the corresponding copy and put
\[
                   Q_{m,d}=\gp{q_1,\ldots,q_m}.
\]
This finite group has exponent dividing \(d\). Every finite group
of exponent dividing \(d\) with a specified generating \(m\)-tuple
is an image of \(Q_{m,d}\) under a homomorphism taking the \(q_i\)
to the specified generators. Indeed, up to isomorphism, one of
the coordinate projections has this property.

For each \(h\in Q_{m,d}\), choose a word \(t_h\) in
\(x_1,\ldots,x_m\) without inverses representing \(h\) at
\((q_1,\ldots,q_m)\), taking \(t_1=1\). We can compute these words
by starting at \(1\) and successively multiplying on the right by
the \(q_i\), since \(q_i^{-1}=q_i^{d-1}\). Let \(\Sigma_{m,d}\)
consist of the identities
\begin{equation}\label{schreier}
           t_h x_i\approx t_{h q_i}
           \qquad(h\in Q_{m,d},\ 1\le i\le m).
\end{equation}

\begin{lemma}\label{basislemma}
A group \(G\) satisfies \(\Sigma_{m,d}\) if and only if every
\(m\)-generator subgroup of \(G\) is finite and has exponent
dividing \(d\).
\end{lemma}
\begin{proof}
Suppose that \(G\models\Sigma_{m,d}\). Iterating \eqref{schreier}
from \(h=1\) gives \(x_i^d\approx t_{q_i^d}=1\). Thus, for any
tuple \(\mathbf g=(g_1,\ldots,g_m)\) in \(G\), every element
of \(\gp{\mathbf g}\) can be written without inverses. By
\eqref{schreier}, each such word evaluates to one of the finitely
many elements \(t_h(\mathbf g)\).

Conversely, if \(\gp{\mathbf g}\) is finite of exponent dividing
\(d\), the homomorphism \(Q_{m,d}\to\gp{\mathbf g}\) taking
\(q_i\) to \(g_i\) sends \(h\) to \(t_h(\mathbf g)\). Hence
\eqref{schreier} holds at \(\mathbf g\).
\end{proof}

Consequently, \(\bigcup_{m\ge1}\Sigma_{m,d}\) is an equational
basis for \(\R_d\). In particular, \(\R_d\) is a variety.

\subsection{Reduction to simple groups}

\begin{proposition}\label{equiv}
Let \(m\) and \(d\) be positive integers. The following statements
are equivalent.
\begin{enumerate}
\item The variety \(\R_d\) admits a finite equational basis consisting
of identities in at most \(m\) variables.
\item Every infinite finitely generated group \(S\) of exponent
dividing \(d\) satisfies \(r(S)\le m\).
\item Every infinite finitely generated simple group \(S\) of
exponent dividing \(d\) satisfies \(r(S)\le m\).
\end{enumerate}
If these conditions hold, then \(\Sigma_{m,d}\) is an equational
basis for \(\R_d\).
\end{proposition}
\begin{proof}
\imply{1}{2}
If \(r(S)>m\), every assignment of at most \(m\) variables in \(S\)
takes place in a finite subgroup belonging to \(\R_d\). Thus \(S\)
satisfies the given basis and is locally finite, a contradiction.

\smallskip
\noindent\imply{2}{3} This is immediate.

\smallskip
\noindent\imply{3}{2}
Let \(H\) be an infinite \(k\)-generator group of exponent dividing
\(d\), and let \(K\) be the intersection of all normal subgroups
of finite index in \(H\). The diagonal image \(H/K\) in the product
of the finite quotients of \(H\) is an image of \(Q_{k,d}\).
Indeed, for a fixed generating tuple of \(H\), the maps from
\(Q_{k,d}\) to the quotients carrying the \(q_i\) to the corresponding
generators combine to give this epimorphism. Thus \(K\) has finite
index in \(H\), so it is infinite and, by Schreier's lemma, finitely
generated.

If \(L\le K\) has finite index in \(K\), it has finite index in
\(H\). The kernel of the action of \(H\) on the cosets of \(L\)
contains \(K\) and is contained in \(L\). Hence \(L=K\).
Since \(K\) is finitely generated, the union of any nonempty chain
of proper normal subgroups of \(K\) is proper. By Zorn's lemma,
\(K\) has a maximal proper normal subgroup \(D\). Thus \(K/D\)
is infinite, simple and finitely generated. By \textup{(3)} it has
an infinite \(m\)-generator subgroup. Lifting its generators to
\(K\) gives an infinite \(m\)-generator subgroup of \(H\).

\smallskip
\noindent\imply{2}{1}
By \Lem{basislemma}, any group satisfying \(\Sigma_{m,d}\) has
exponent dividing \(d\) and all its \(m\)-generator subgroups are
finite. By \textup{(2)} it has no infinite finitely generated
subgroup. Thus \(\Sigma_{m,d}\) is a finite basis for \(\R_d\).
\end{proof}

In particular, the least possible bound on the number of variables
per identity in a finite basis, if it exists, coincides with the
least positive bound in \Prop{equiv}\textup{(3)}.

\section{Strong left 3-Engel elements}\label{structure}

\subsection{Notation and the main structural result}
For elements \(x,y,g\) of a group \(G\), we write
\[
 x^g=g^{-1}xg,\qquad x^G=\{x^g\mid g\in G\},\qquad
 [x,y]=x^{-1}y^{-1}xy .
\]
We put \([x]=x\) and define commutators of higher weight inductively
by \([x_1,\ldots,x_j]=[[x_1,\ldots,x_{j-1}],x_j]\).
As usual, \(\gamma_i(H)\) denotes the \(i\)th term of the lower central
series of a group \(H\), where \(\gamma_1(H)=H\) and
\(\gamma_{i+1}(H)=[\gamma_i(H),H]\). We write \(\cl H\le c\) if
\(\gamma_{c+1}(H)=1\).

We shall use the following observation. Let \(X\) be a generating set
of \(H\), which need not be finite. Then \(\cl H\le c\) if and only if
\[
               [x_1,\ldots,x_{c+1}]=1
               \quad\text{for all }x_1,\ldots,x_{c+1}\in X.
\]
Indeed, the necessity is clear. To prove the sufficiency, observe
that each commutator of weight \(c\) in the elements of \(X\)
commutes with all the elements of \(X\) and hence belongs to \(Z(H)\).
For \(c=1\) this gives the assertion. For \(c>1\), applying the
induction hypothesis to \(H/Z(H)\) gives \(\gamma_c(H)\le Z(H)\),
as required.

Following Hadjievangelou and Traustason~\cite{ht}, we call \(a\in G\)
a \emph{strong left \(3\)-Engel element} of \(G\) if
\begin{equation}\label{classes}
 \cl\gp{a,a^g}\le2,\qquad
 \cl\gp{a,a^g,a^h}\le3\qquad(g,h\in G).
\end{equation}
For brevity, we shall say that \(a\) is \emph{strong in \(G\)}.
Clearly, any two conjugates of such an element generate a group
of nilpotency class at most two, and any three generate a group
of nilpotency class at most three. Indeed, by a simultaneous
conjugation we may take the first of the conjugates to be \(a\).

The following theorem is the main group-theoretic result of this paper.

\begin{theorem}\label{strong}
Let \(p\) be a prime, let \(e\ge1\), and let \(G\) be a locally finite
group of exponent dividing \(p^e\). Every nontrivial normal subgroup
\(W\) of \(G\) contains an element of order \(p\) which is strong in \(G\).
\end{theorem}

To see the relevance of \Thm{strong} to \Prop{equiv}, recall that
the normal closure of a strong left \(3\)-Engel element is locally
nilpotent~\cite[Theorem~1.2]{ht}. Suppose that an infinite finitely
generated simple group of bounded exponent contains a nonidentity
strong element. Then its normal closure is the whole group, and so
the group is locally nilpotent. Being finitely generated, it is
nilpotent. Since the factors of its lower central series are finitely
generated torsion abelian groups, they are finite, a contradiction.
We shall use this observation in \Sec{primecase}.

The proof of \Thm{strong} occupies the remainder of this section and
the next three sections. Suppose, to the contrary, that \(G\) and
\(W\) form a counterexample, and put \(q=p^e\). Observe that every
finite subgroup of \(G\) is a \(p\)-group. Also, we may assume that
\(q\ge3\), since every group of exponent dividing two is abelian.

We first observe that every nontrivial normal subgroup of \(G\)
contained in \(W\) is nonabelian. Indeed, if such a subgroup were
abelian, then any element of order \(p\) in it would commute with
all its conjugates and hence satisfy~\eqref{classes}.

\subsection{Elementary abelian subgroups}
For each finite subgroup \(F\) of \(G\), we denote by
\(\mathcal E_W(F)\) the set of all finite elementary abelian
subgroups of \(W\) normalized by \(F\). Each \(V\in\mathcal E_W(F)\)
can be regarded as a right \(\Fp F\)-module, with \(F\) acting on
\(V\) by conjugation. In particular, for \(v\in V\) and \(x\in F\),
the vector \(v(x-1)\) corresponds to the group element \([v,x]\).
Throughout the proof, we shall use both additive and multiplicative
notation for \(V\), the zero vector corresponding to the identity
element of the group.

The following lemma shows that the actions on the members of
\(\mathcal E_W(F)\), taken together, distinguish the elements of
\(F\cap W\).

\begin{lemma}\label{faith}
For every finite \(F\le G\) we have
\[
             \bigcap_{V\in\mathcal E_W(F)} C_{F\cap W}(V)=1 .
\]
\end{lemma}
\begin{proof}
Denote the intersection by \(K\). Since \(F\) normalizes both
\(W\) and every \(V\in\mathcal E_W(F)\), each of the centralizers
in the intersection is normal in \(F\). Hence \(K\trianglelefteq F\).
Suppose that \(K\ne1\). By the class equation for the conjugation
action of the finite \(p\)-group \(F\) on \(K\), we have
\(K\cap Z(F)\ne1\). Choose an element \(c\) of order \(p\) in
\(K\cap Z(F)\).

Since \(1\ne\gp{c^G}\le W\), the normal closure of \(c\) in \(G\)
is nonabelian. Consequently, \([c,c^g]\ne1\) for some \(g\in G\).
Indeed, otherwise all the conjugates of \(c\) would commute pairwise.
Among all such \(g\), choose one for which the finite group
\(L=\gp{F,g}\) has least order. As \(c\in Z(F)\), we have \(F<L\).
Let \(D\) be a maximal subgroup of \(L\) containing \(F\). Being a
maximal subgroup of a finite \(p\)-group, \(D\) is normal in \(L\).

We claim that the \(F\)-conjugates of \(c^g\) commute pairwise.
For any \(f\in F\), put \(h=gfg^{-1}\). Then \(h\in D\), and so
\(\gp{F,h}\le D<L\). By the choice of \(g\), we have \([c,c^h]=1\).
It follows that
\[
              1=[c,c^h]^g=[c^g,(c^g)^f].
\]
Since \(f\) was arbitrary, the claim follows by conjugating this
equality by the elements of \(F\).

Thus \(V=\gp{(c^g)^F}\) is an elementary abelian group. Clearly,
\(V\le W\) and \(F\) normalizes \(V\), whence \(V\in\mathcal E_W(F)\).
Since \(c\in K\), it follows that \(c\) centralizes \(V\), contrary
to \([c,c^g]\ne1\).
\end{proof}

\subsection{A quotient of the group algebra}
In order to deal with the actions considered above for different
finite subgroups \(F\) of \(G\), we introduce a quotient of the group
algebra \(\Fp G\). For \(u\in\Fp G\), let \(\supp u\) denote the
set of elements of \(G\) having nonzero coefficient in \(u\). Put
\[
 \mathcal I_W=\bigcup_{\substack{F\le G\\ |F|<\infty}}
 \{u\in\Fp F\mid Vu=0\text{ for every } V\in\mathcal E_W(F)\}.
\]

We first verify that \(\mathcal I_W\) is a two-sided ideal of
\(\Fp G\). Let \(F\le F_1\) be finite subgroups of \(G\).
Then \(\mathcal E_W(F_1)\subseteq\mathcal E_W(F)\), and the action
of any \(u\in\Fp F\) on a member of \(\mathcal E_W(F_1)\) is
unchanged upon restriction from \(F_1\) to \(F\). Consequently,
if \(F\) satisfies the condition in the definition of \(\mathcal I_W\)
for \(u\), then so does \(F_1\). As any two finite subgroups of
\(G\) generate a finite subgroup, the union is an \(\Fp\)-subspace.
Now let \(u\in\mathcal I_W\) and \(v\in\Fp G\). Enlarging \(F\)
if necessary, we may assume that \(\supp v\subseteq F\) and
\(Vu=0\) for every \(V\in\mathcal E_W(F)\). Since \(Vv\subseteq V\),
we have \(Vuv=Vvu=0\) for each such \(V\). This proves our assertion.

Let \(R=\Fp G/\mathcal I_W\). For \(x\in G\), we denote the image
of \(x\) in \(R\) by \(\widehat x\) and put \(D_x=\widehat x-1\).
For \(X\in R\) and \(g\in G\), we write
\(X^g=\widehat g^{-1}X\widehat g\). In particular, \(D_x^g=D_{x^g}\).

\begin{lemma}\label{quotient}
The homomorphism \(G\to R^\times\), \(x\mapsto\widehat x\), is
injective on \(W\). Moreover, let \(u,v_1,\ldots,v_k\in\Fp G\)
be such that \(u\) has nonzero image in \(R\) and each \(v_i\)
has zero image in \(R\). For any finite subset \(Y\) of \(G\), there
exist a finite subgroup \(F\) of \(G\) containing \(Y\) and the
supports of all these elements, and a subgroup \(V\in\mathcal E_W(F)\)
such that
\[
                  Vu\ne0,\qquad Vv_1=\cdots=Vv_k=0.
\]
\end{lemma}
\begin{proof}
Let \(1\ne x\in W\). For every finite subgroup \(F\) containing
\(x\), it follows from \Lem{faith} that there exists a
\(V\in\mathcal E_W(F)\) such that \(V(x-1)\ne0\). Hence
\(x-1\notin\mathcal I_W\), proving the first assertion.

For each \(i\), choose a finite subgroup \(F_i\) such that
\(v_i\in\Fp F_i\) and \(Vv_i=0\) for every \(V\in\mathcal E_W(F_i)\).
Let \(F\) be the subgroup generated by \(F_1,\ldots,F_k\),
\(Y\) and \(\supp u\). Then \(F\) is finite, and each member
of \(\mathcal E_W(F)\) is annihilated by all the \(v_i\).
Since \(u\notin\mathcal I_W\), at least one member of
\(\mathcal E_W(F)\) is not annihilated by \(u\).
\end{proof}

Observe that an arbitrary \(V\in\mathcal E_W(F)\) need not be
an \(R\)-module. In applying a finite list of relations in \(R\)
to such a \(V\), we shall first choose \(F\) as in the proof of
\Lem{quotient}.

\subsection{An algebraic criterion}
We conclude this section by giving a sufficient condition for an
element of \(W\) to be strong in \(G\). For any two units \(x,y\)
of an associative algebra with identity, we have
\begin{equation}\label{diff}
 [x,y]-1=x^{-1}y^{-1}\big((x-1)(y-1)-(y-1)(x-1)\big).
\end{equation}
In particular, if \(X^2=Y^2=XYX=YXY=0\), then
\begin{equation}\label{exact}
             [1+X,1+Y]=1+XY-YX .
\end{equation}
Indeed, \((1+X)^{-1}=1-X\) and \((1+Y)^{-1}=1-Y\), and both
\(X\) and \(Y\) annihilate \(XY-YX\) on the left.

\begin{lemma}\label{criterion}
Let \(x\in W\). Suppose that \(X^2=XYX=0\) whenever \(X,Y\) belong
to \(\{D_{x^g}\mid g\in G\}\). Then \(x\) is strong in \(G\).
\end{lemma}
\begin{proof}
Let \(X,Y,Z\) be arbitrary members of the indicated set. Since
\(1+Z\) is the image of a conjugate of \(x\), the element
\((1-Z)Y(1+Z)\) belongs to the same set. By hypothesis,
\[
 0=X(1-Z)Y(1+Z)X=XYZX-XZYX,
\]
where we have used \(XYX=ZYZ=0\). Thus
\begin{equation}\label{swap}
                        XYZX=XZYX .
\end{equation}

Observe that every product of length three in any two of
\(X,Y,Z\) is zero. We claim that every product of length five in
\(X,Y,Z\) is also zero. Indeed, in a nonzero product two occurrences
of the same letter can be neither adjacent nor separated by just one
letter. Hence, up to a permutation of \(X,Y,Z\), the only possibility
is \(XYZXY\). However, by~\eqref{swap},
\(XYZXY=XZYXY=0\), proving the claim.

Put \(U=XY-YX\). It follows from~\eqref{exact} that
\([1+X,1+Y]=1+U\). Since \(XU=UX=YU=UY=0\), this commutator
centralizes both \(1+X\) and \(1+Y\). Thus these two elements
generate a group of nilpotency class at most two.

We next consider the group generated by \(1+X,1+Y,1+Z\).
Clearly, \(U^2=0\), and \(UZU=0\) by the claim. Moreover,
\(ZUZ=ZXYZ-ZYXZ=0\) by~\eqref{swap}. Applying~\eqref{exact}
to \(U\) and \(Z\), we obtain
\[
 [1+X,1+Y,1+Z]=1+L,\qquad L=UZ-ZU.
\]
Expanding the products and using~\eqref{swap}, we have
\[
\begin{aligned}
 LX-XL&=XYZX-XZYX=0,\\
 LY-YL&=-YXZY+YZXY=0,\\
 LZ-ZL&=-2ZUZ=0.
\end{aligned}
\]
Thus the commutator \([1+X,1+Y,1+Z]\) centralizes all three
generators. The same argument applies to any permutation of the
generators, while a commutator of weight three involving at most
two of them is already trivial. Consequently, every commutator
of weight four in the three generators is trivial.

Finally, all the conjugates of \(x\) belong to \(W\), and the
homomorphism in \Lem{quotient} is injective on \(W\). Hence the
two class bounds just proved in \(R^\times\) give~\eqref{classes}
in \(G\), as required.
\end{proof}

\section{A family of commuting word values}\label{tuples}

To apply \Lem{criterion} we first seek \(1\ne z\in W\) with
\(D_z^2=0\). We need some freedom to vary \(z\), since in
\Sec{products} we shall consider products of differences associated
with several of its conjugates.

\subsection{A central word}
Let \(n\ge2\) and \(b\ge1\) be integers. In \Sec{products} we
shall consider products of length at most \(n\) and change at
most \(b\) columns at a time. In \Sec{conclusion} we take \(n=6\)
and \(b=4\). Put \(k=\lceil\log_2(q-1)\rceil\) and \(L=b+2\),
and fix an integer \(m\) such that
\begin{equation}\label{size}
                     m>2kL+n+2b.
\end{equation}

Let \(c\) be the largest nilpotency class of an \(m\)-generator
subgroup of \(W\). Such a maximum exists. Indeed, these subgroups
are finite \(p\)-groups by local finiteness, and their orders are
bounded by \(B(m,q)\). Also \(c\ge2\), since \(W\) is nonabelian.
Choose \(\ptu=(p_1,\ldots,p_m)\in W^m\) such that \(\gp{\ptu}\)
has class \(c\), where \(\gp{\ptu}\) denotes the subgroup generated
by the entries of \(\ptu\). By the observation in \Sec{structure},
there is a commutator
\[
           w=[x_{j_1},\ldots,x_{j_c}]\qquad(1\le j_r\le m)
\]
with \(w(\ptu)\ne1\). The choice of \(c\) gives
\begin{equation}\label{maximal}
 w(\btu)\in\gamma_c(\gp{\btu})\le Z(\gp{\btu})
                         \qquad(\btu\in W^m).
\end{equation}
Thus the value of \(w\) commutes with every entry of the tuple,
even after any of the entries have been replaced by elements of
\(W\). We use the class bound only for this fixed number of
generators.

\subsection{A common entry}
Regard tuples in \(W^m\) as the rows of an array. On arrays of
\(2^i\) rows define the words \(\Phi_i\) recursively by
\begin{equation}\label{word}
 \Phi_0(\btu)=w(\btu),\qquad
 \Phi_{i+1}(\mathcal A,\mathcal B)=
            [\Phi_i(\mathcal A),\Phi_i(\mathcal B)] .
\end{equation}
Here \((\mathcal A,\mathcal B)\) is obtained by placing the rows
of \(\mathcal B\) below those of \(\mathcal A\).

\begin{lemma}\label{common}
Suppose that a column of \(\mathcal A\) has the same entry \(x\)
in all \(2^i\) rows. Let \(F\) be generated by the entries of
\(\mathcal A\) and put \(a=\Phi_i(\mathcal A)\). Then \(a\)
commutes with \(x\) and
\[
             V(a-1)\subseteq V(x-1)^{2^i}
                   \qquad(V\in\mathcal E_W(F)).
\]
In particular, if \(i=k\), then \(a=1\).
\end{lemma}
\begin{proof}
Every row value commutes with \(x\) by \eqref{maximal}, and hence
so does \(a\). Fix \(V\in\mathcal E_W(F)\). For \(i=0\), replace
the indicated entry \(x\) by \(xv\), where \(v\in V\). The new row
value has the form \(au\), \(u\in V\), as is seen by passing to
\(FV/V\). Since \(V\le W\), \eqref{maximal} gives
\((au)(xv)=(xv)(au)\). Moving the elements of \(V\) to the right
and using \(ax=xa\), we obtain
\[
                  ux+v=va+u,\qquad v(a-1)=u(x-1).
\]
This proves the assertion for one row.

Suppose \(i\ge1\) and write \(a=[a_1,a_2]\), where \(a_1,a_2\)
are the values on the two halves of \(\mathcal A\). The subgroup
generated by either half normalizes \(V\). By induction and the
commutativity of each \(a_j\) with \(x\), for \(r\ge0\) we have
\[
 V(x-1)^r(a_j-1)=V(a_j-1)(x-1)^r
                  \subseteq V(x-1)^{r+2^{i-1}}.
\]
Applying this inclusion twice, in either order, and using
\eqref{diff} in \(\Fp F\) gives the required inclusion for \(a\),
since \(Va_1^{-1}a_2^{-1}=V\).

Finally, \((xv)^q=x^q=1\) for all \(v\in V\). Thus
\(V(1+x+\cdots+x^{q-1})=0\). Since
\(1+X+\cdots+X^{q-1}=(X-1)^{q-1}\) over \(\Fp\), we get
\(V(x-1)^{q-1}=0\). For \(i=k\) we have \(2^k\ge q-1\), so
\(a\in F\cap W\) centralizes every member of \(\mathcal E_W(F)\).
Now \Lem{faith} gives \(a=1\).
\end{proof}

\subsection{Changing columns}\label{array}
A change in a column means that any of its entries may be replaced
independently by elements of \(W\). We call column \(j\)
\emph{unchanged} if all its entries are \(p_j\).

\begin{lemma}\label{interval}
For some \(0\le i<k\) there is an array \(\mathcal A_0\) of
\(2^i\) rows with more than \(n+2b\) unchanged columns such that
\(\Phi_i(\mathcal A_0)\ne1\) and the values of \(\Phi_i\) obtained
by changing at most \(L\) columns of \(\mathcal A_0\) commute
pairwise.
\end{lemma}
\begin{proof}
Start with the one-row array \(\ptu\), for which \(\Phi_0(\ptu)\ne1\).
At stage \(i\), suppose that two arrays obtained from the current
one by changing at most \(L\) columns in each give noncommuting
values. Place one below the other. By \eqref{word} the value of
\(\Phi_{i+1}\) on the new array is nontrivial. At most \(2L\)
previously unchanged columns cease to be unchanged, since both
arrays were obtained from the same one.

After \(i\) steps at least \(m-2iL\) columns are unchanged.
If we reached stage \(k\), \eqref{size} would give a common
entry in some column, contrary to \Lem{common}. Thus the process
stops at an array \(\mathcal A_0\) with the required properties.
\end{proof}

Fix \(i,\mathcal A_0\) as in \Lem{interval} and put
\(\Phi=\Phi_i\) and \(z=\Phi(\mathcal A_0)\).
For \(0\le j\le L\), let \(\mathcal L_j\) consist of the values
of \(\Phi\) obtained by changing at most \(j\) columns of
\(\mathcal A_0\). Thus
\[
        \{z\}=\mathcal L_0\subseteq\mathcal L_1\subseteq\cdots
             \subseteq\mathcal L_L\subseteq W,
\]
and the elements of \(\mathcal L_L\) commute pairwise. Put
\begin{equation}\label{Mg}
 H=\gp{\mathcal L_1},\qquad
 M_1=\spn_{\Fp}\{D_x\mid x\in\mathcal L_1\},\qquad
 M_g=M_1^g\quad(g\in G).
\end{equation}
Products of subspaces of \(R\) are understood to be the linear
spans of the corresponding products of elements.

\begin{lemma}\label{square}
For \(x,y\in\mathcal L_{L-1}\) we have \(D_xD_y=0\). Consequently,
\[
             M_g^2=0,\qquad M_g=\{D_h\mid h\in H^g\}
                      \quad(g\in G),
\]
and \(z\) has order \(p\).
\end{lemma}
\begin{proof}
Choose arrays giving \(x,y\), each differing from \(\mathcal A_0\)
in at most \(L-1\) columns. Let \(F\) be generated by all their
entries, let \(V\in\mathcal E_W(F)\) and take \(v\in V\).
Conjugating each entry \(t\) of the first array by \(v\) replaces
it by \(t[t,v]\), with \([t,v]\in V\). Denote by \(x_j\) the
value obtained by conjugating just the entries in column \(j\).
We claim that
\begin{equation}\label{change}
                      x^{-1}x^v=\prod_{j=1}^m(x^{-1}x_j).
\end{equation}
Indeed, in evaluating a word on entries \(t_rv_r\), with
\(t_r\in F\) and \(v_r\in V\), move all factors from \(V\) to
the right. Each occurrence of \(v_r^{\pm1}\) contributes a
conjugate by an element of \(F\) depending only on the original
entries and the position in the word. As \(V\) is abelian, these
contributions may be collected by column. Those from column \(j\)
give precisely \(x^{-1}x_j\).

Each \(x_j\) belongs to \(\mathcal L_L\), since only one further
column may have changed. Thus every factor in \eqref{change}
commutes with \(y\), even though conjugating the whole array may
change every column. Hence \([v,x,y]=1\), or \(v(x-1)(y-1)=0\).
As \(V\) and \(v\) were arbitrary, \(D_xD_y=0\) in \(R\).

It follows that \(M_1^2=0\). Multiplication in \(1+M_1\) amounts
to addition in \(M_1\). Since the ground field is the prime field,
the image of \(H\) is \(1+M_1\). Conjugation gives the assertions
about \(M_g\). Finally, \(\widehat z^{\,p}=(1+D_z)^p=1\).
As \(1\ne z\in W\), \Lem{quotient} gives \(|z|=p\).
\end{proof}

\begin{lemma}\label{return}
Let \(F\) be a finite subgroup of \(G\) containing the entries of
\(\mathcal A_0^g\), where \(g\in G\). If \(V\in\mathcal E_W(F)\),
then \([V,z^g]\le H^g\). In particular, \(D_\eta\in M_g\) for
every \(\eta\in V(z^g-1)\), regarded as a group element.
\end{lemma}
\begin{proof}
Apply \eqref{change} to the array \(\mathcal A_0^g\). Each
individual change gives a value in \(\mathcal L_1^g\), since
conjugating back by \(g^{-1}\) leaves at most one column of
\(\mathcal A_0\) altered and \(W\) is normal in \(G\). Thus
\([z^g,v]\in H^g\) for every \(v\in V\). The last assertion
follows from \Lem{square}.
\end{proof}

\section{Products with repeated indices}\label{products}

We extend the equality \(M_g^2=0\) to certain products in which
the occurrences of an index are separated. We shall use the lower
central series of a finite \(p\)-group \(Q\) containing the entries
of the arrays in question.

\begin{lemma}\label{cancel}
Let \(a\ge1\). If two arrays over \(Q\) agree entrywise modulo
\(\gamma_a(Q)\), their values under \(\Phi\) agree modulo
\(\gamma_{a+1}(Q)\).
\end{lemma}
\begin{proof}
Modulo \(\gamma_{a+1}(Q)\) the corresponding entries differ by
central factors. Since \(w\) is a commutator of weight at least
two, these factors cancel in the value of \(w\) on each row.
The assertion follows from \eqref{word}.
\end{proof}

\begin{theorem}\label{repeated}
For the subspaces defined in \eqref{Mg} the following statements hold.
\begin{enumerate}
\item[\textup{(1)}] Suppose that \(b\ge2^{n-2}\). Let \(1\le l\le n\)
and \(g_1,\ldots,g_l\in G\). If every index occurring in the list
\(g_1,\ldots,g_l\) occurs at least twice, then
\[
                         M_{g_1}\cdots M_{g_l}=0.
\]
\item[\textup{(2)}] Suppose that \(n=6\) and \(b=4\). For any three
subspaces \(A,B,C\) of the form \(M_g\), we have
\[
             ABAB=0,\qquad ABACBC=0,\qquad ABCACB=0.
\]
The subspaces need not be distinct.
\end{enumerate}
\end{theorem}
\begin{proof}
Write the product as \(M_{g_1}\cdots M_{g_l}\), choosing in
\textup{(2)} one index for each letter. By \eqref{Mg} it suffices
to prove
\[
             D_{x_1}\cdots D_{x_l}=0,\qquad
             x_i=\Phi(\mathcal A_i)\in\mathcal L_1^{g_i},
\]
where \(\mathcal A_i\) is obtained by changing at most one column
of \(\mathcal A_0\) and then conjugating by \(g_i\). The entries
of all the \(\mathcal A_i\) generate a finite \(p\)-group \(Q\le W\).

\smallskip
\noindent\emph{Choice of columns.}
Of the more than \(n+2b\) unchanged columns of \(\mathcal A_0\)
in \Sec{array}, discard the at most \(l\) changed in forming the
\(\mathcal A_i\) before conjugation. Choose two disjoint sets of
\(b\) remaining columns each. Assign the first set to the first
occurrence of each index and the second to all later occurrences,
using letters in place of indices in \textup{(2)}. Denote the set
assigned to position \(i\) by \(C_i\). For each \(i\) choose
another occurrence \(j=j(i)\) of the same index or letter with
\(C_i\cap C_j=\varnothing\). In particular, \(g_i=g_j\).

Let \(T_i\) be the set of positions strictly between \(i\) and \(j\).
Take \(\mathcal J_i\) to consist of all subsets of \(T_i\), with
one exception. In \textup{(2)} the only interval of length greater
than two is \(CAC\) between the two occurrences of \(B\) in
\(ABCACB\). For this interval take just the four subsets containing
the middle position. Thus \(|\mathcal J_i|\le b\) in both cases.
Assign a distinct column of \(C_i\) to each nonempty
\(J\in\mathcal J_i\).

For \(t_k\in Q\), \(k\ne i\), form the group elements
\[
              h_J=\prod_{k\in J}^{\nearrow}t_k,\qquad
              h_\varnothing=1,
\]
where the order is increasing. In \(\mathcal A_i\) multiply every
entry of the column assigned to \(J\) on the right by \(h_J\) if
\(j<i\), and by \(h_J^{-1}\) if \(i<j\). Denote the value of
\(\Phi\) after all these changes by \(Z_i((t_k)_{k\ne i})\).
It lies in \(Q\cap(\mathcal L_{L-1})^{g_i}\), since before
conjugation at most \(1+b=L-1\) columns have changed and \(W\)
is normal in \(G\). In particular \(Z_i(1,\ldots,1)=x_i\).

\smallskip
\noindent\emph{The subgroups generated by the values.}
Take the least tuple of subgroups \(K_i\le Q\) satisfying
\[
                  Z_i\Bigl(\prod_{k\ne i}K_k\Bigr)\subseteq K_i
                  \qquad(1\le i\le l).
\]
It exists by intersection, since we may initially take every
subgroup equal to \(Q\). In fact,
\begin{equation}\label{Kgen}
             K_i=\gp{Z_i\Bigl(\prod_{k\ne i}K_k\Bigr)},
\end{equation}
since the subgroups on the right themselves satisfy the inclusions.
Indeed, if we denote them by \(K_i'\), then \(K_i'\le K_i\)
and \(Z_i(\prod_{k\ne i}K_k')\subseteq K_i'\). Minimality gives
the reverse inclusions.
In particular \(x_i\in K_i\). By \Lem{square}, the differences
of the displayed generators for any one index span a subspace of
square zero. Since \((1+U)(1+V)=1+U+V\) in the corresponding
group of units, we have
\begin{equation}\label{same}
 \begin{aligned}
 D_{uv}&=D_u+D_v &&(u,v\in K_i),\\
 D_uD_v&=0 &&(u\in K_i,\ v\in K_j,\ g_i=g_j).
 \end{aligned}
\end{equation}
Moreover, replacing any argument \(t\) of \(Z_i\) by \(tv\),
where \(v\in\gamma_a(Q)\), leaves every column multiplier unchanged
modulo \(\gamma_a(Q)\). Thus by \Lem{cancel},
\begin{equation}\label{deeper}
               Z_i(t)^{-1}Z_i(tv)\in\gamma_{a+1}(Q),
\end{equation}
where we suppress the other arguments.

\smallskip
\noindent\emph{Vanishing upon substitution.}
Put \(P(t_1,\ldots,t_l)=D_{t_1}\cdots D_{t_l}\) for \(t_k\in K_k\).
We claim that for every \(i\),
\begin{equation}\label{substitution}
        P(t_1,\ldots,t_{i-1},Z_i((t_k)_{k\ne i}),t_{i+1},\ldots,t_l)=0 .
\end{equation}
Fix \(i\), set \(j=j(i)\), and write \(Y=D_{Z_i}\) for the
difference of the value in \eqref{substitution}. For nonempty
\(J\in\mathcal J_i\), let \(r\) be its assigned column and put
\(d=\widehat{p_r^{g_i}}\), \(h=\widehat{h_J}\). Every array giving
a generator of \(K_j\) still has \(p_r^{g_i}\) throughout column
\(r\), since \(C_i\cap C_j=\varnothing\). By \eqref{maximal} and
\eqref{word}, each generator commutes with this entry. Thus
\(D_{t_j}\) commutes with \(d\). For the same reason \(Y\)
commutes with \(dh\) if \(j<i\) and with \(dh^{-1}\) if \(i<j\).
By \eqref{same},
\[
\begin{aligned}
 D_{t_j}hY&=d^{-1}D_{t_j}(dh)Y
           =d^{-1}D_{t_j}Y(dh)=0 &&(j<i),\\
 YhD_{t_j}&=Y(dh^{-1})^{-1}dD_{t_j}
           =(dh^{-1})^{-1}YD_{t_j}d=0 &&(i<j).
\end{aligned}
\]
For \(J=\varnothing\) the same vanishing follows directly from
\eqref{same}.

The \emph{same} \(Y\) works for all these terms. We can therefore
replace \(h\) in the vanishing products by
\(\prod_{k\in T_i}^{\nearrow}D_{t_k}\). Indeed, expanding
\(D_{t_k}=\widehat{t_k}-1\) gives a linear combination of the
\(\widehat{h_J}\) for \(J\in\mathcal J_i\), except that for the
interval \(CAC\) we use the following shorter expansion. Write
the three differences as \(U,V,U'\). Since \(UU'=0\) by
\eqref{same},
\[
\begin{aligned}
 UVU'&=U(1+V)U'\\
     &=(1+U)(1+V)(1+U')-(1+U)(1+V)\\
     &\quad -(1+V)(1+U')+(1+V).
\end{aligned}
\]
These are precisely the four terms specified above. This proves
that the subproduct from one occurrence to the other vanishes,
giving \eqref{substitution}.

\smallskip
\noindent\emph{Removing the substitutions.}
Suppose that \(P\) is nonzero. By \eqref{same} it is additive in
each argument. We successively fix arguments of \(P\), keeping
the resulting map nonzero and preserving \eqref{substitution} for
each unfixed position \(i\). In \(Z_i\) the arguments corresponding
to fixed positions will remain arbitrary in their respective
subgroups, independently of the values fixed in \(P\).

While at least two positions remain, choose \(a\) largest such
that the current map has a nonzero value with some unfixed
argument \(v\in K_r\cap\gamma_a(Q)\), maximizing over \emph{all}
unfixed positions \(r\). This is possible since \(Q\) is nilpotent.
Fix \(v\) in position \(r\) of \(P\). To check the assertion for
another unfixed position \(i\), suppress all but positions \(r,i\)
and denote the current map before fixing \(v\) by \(B(t,u)\),
with \(t\) in position \(r\). For any \(t\in K_r\),
\[
\begin{aligned}
 0&=B(tv,Z_i(tv))-B(t,Z_i(t))\\
  &=B(v,Z_i(t))+B(tv,Z_i(t)^{-1}Z_i(tv)).
\end{aligned}
\]
By \eqref{deeper} the last argument belongs to
\(K_i\cap\gamma_{a+1}(Q)\), so the last term is zero by maximality
of \(a\). Thus \(B(v,Z_i(t))=0\) with \(t\) still arbitrary,
as required.

The last remaining map is a nonzero homomorphism from some \(K_i\)
to the additive group of \(R\) vanishing on all the generators
in \eqref{Kgen}, a contradiction. Hence \(P=0\). Taking \(t_i=x_i\)
for every \(i\) completes the proof.
\end{proof}

\section{Proof of the structural theorem}\label{conclusion}
To complete the proof of \Thm{strong}, take \(n=6\) and \(b=4\)
in the construction of \Sec{tuples}. We shall use only
\Thm{repeated}\textup{(2)}. The difficulty in applying
\Lem{criterion} is that the index of \(Y\) in \(XYX\) may occur
only once. We first derive an identity that permits one such
index. Put
\[
              \mathcal M=\sum_{\rho\in G} M_\rho .
\]
Since \(M_\rho^g=M_{\rho g}\) for all \(\rho,g\in G\), the subspace
\(\mathcal M\) of \(R\) is invariant under conjugation. Recall from
\Lem{square} that every element of \(M_\rho\) can be written in
the form \(D_x\) for some \(x\in H^\rho\). In what follows we use
this observation only for elements of the individual subspaces
\(M_\rho\). We do not assume that it holds for their sum.

\subsection{Inserting a factor with an arbitrary index}
Fix \(\rho,\sigma\in G\) and \(T\in M_\sigma\). Let
\[
          E_{\rho,T}=\spn_{\Fp}\{A T B\mid A,B\in M_\rho\}.
\]
Clearly, \(E_{\rho,T}^2=0\), since \(M_\rho^2=0\). We shall show
that a product of two elements of \(E_{\rho,T}\) remains zero
when any element of \(\mathcal M\) is inserted between them.
The resulting product involves seven factors, and the index
of the middle factor may occur only once. For both reasons
\Thm{repeated} cannot be applied directly.

\begin{lemma}\label{insert}
For the above choices, \(E_{\rho,T}\mathcal M E_{\rho,T}=0\).
\end{lemma}
\begin{proof}
By linearity it suffices to prove
\begin{equation}\label{seven}
                   A_1 T A_2 S A_3 T A_4=0
\end{equation}
for \(A_1,A_2,A_3,A_4\in M_\rho\) and \(S\in M_\kappa\), where
\(\kappa\in G\) is arbitrary. Choose \(u\in H^\kappa\) with
\(S=D_u\). Since \(S^2=0\), we have \(\widehat u=1+S\) and
\(\widehat u^{-1}=1-S\).

Conjugate \(A_1\) and \(A_2\) by \(u\). Then
\(A_1^u,A_2^u\in M_{\rho u}\). Applying the identity \(ABACBC=0\)
of \Thm{repeated}\textup{(2)} with \(A=M_{\rho u}\), \(B=M_\sigma\)
and \(C=M_\rho\), we obtain
\[
                 A_1^u T A_2^u A_3 T A_4=0.
\]
Substituting \(A_i^u=(1-S)A_i(1+S)\) for \(i=1,2\), cancelling the
leftmost unit \(1-S\) and using \(A_2A_3=0\), we get
\begin{equation}\label{sixstart}
               A_1(1+S)T(1-S)A_2 S A_3 T A_4=0.
\end{equation}
The identities \(ABCACB=0\) and \(ABAB=0\) of
\Thm{repeated}\textup{(2)} give, respectively,
\begin{equation}\label{six}
          S T A_2 S A_3 T=0,\qquad S A_2 S A_3=0 .
\end{equation}
Indeed, the indices in the first product are
\(\kappa,\sigma,\rho,\kappa,\rho,\sigma\), and those in the
second are \(\kappa,\rho,\kappa,\rho\).
Expand \((1+S)T(1-S)=T+ST-TS-STS\) in \eqref{sixstart}.
Both terms arising from \(-TS\) and \(-STS\) contain the
subproduct \(SA_2SA_3\) and hence vanish. The term arising
from \(ST\) vanishes by the first equality in \eqref{six}.
The remaining term gives \eqref{seven}.
\end{proof}

\subsection{Interchanging the outside factors}
We next use \Lem{insert} to show that the sum \(ATB+BTA\)
vanishes whenever \(A,B\in M_\rho\) and \(T\in M_\sigma\).
To this end we shall realize the negative of this sum as the
difference corresponding to a commutator in \(W\).

\begin{lemma}\label{unpaired}
For \(A,B\in M_\rho\) and \(T\in M_\sigma\) we have
\begin{equation}\label{interchange}
                          ATB=-BTA .
\end{equation}
\end{lemma}
\begin{proof}
Choose \(a',b'\in H^\rho\) and \(t'\in H^\sigma\) with
\(D_{a'}=A\), \(D_{b'}=B\) and \(D_{t'}=T\). Put
\(X=B^{t'}=D_{(b')^{t'}}\). Then
\[
 X=(1-T)B(1+T)=B+BT-TB-TBT .
\]
Since \(M_\rho^2=0\) and \(ATBT=TBTA=0\) by the identity
\(ABAB=0\) of \Thm{repeated}\textup{(2)}, we have
\[
             AX=-ATB,\qquad XA=BTA .
\]
Consequently, \(AXA=-ATBA=0\), since \(BA=0\). Moreover,
\[
          XAX=-XATB=-BTATB=0,
\]
where the last equality follows from \(BTAT=0\) by the same
identity. As \(A^2=X^2=0\), formula \eqref{exact} applied to
\(u=[a',(b')^{t'}]\) gives
\begin{equation}\label{twoforms}
     U:=D_u=AX-XA=-ATB-BTA=X-X^{a'} .
\end{equation}
The last equality follows by expanding \((1-A)X(1+A)\) and using
\(AXA=0\).

It follows from the equality \(U=-ATB-BTA\) that
\(U\in E_{\rho,T}\), and hence \(U^2=0\). On the other hand,
\(X\in M_{\rho t'}\) and \(X^{a'}\in M_{\rho t'a'}\). Thus the
expression \(X-X^{a'}\) shows that \(U\in\mathcal M\).
As \(\mathcal M\) is invariant under conjugation, we obtain
\(U^j\in\mathcal M\) for every \(j\in G\). By \Lem{insert},
\[
             U U^j U=0\qquad(j\in G).
\]
For arbitrary \(g,h\in G\) we therefore have
\[
   (U^g)^2=0,\qquad U^gU^hU^g=(U U^{hg^{-1}} U)^g=0.
\]
Since \(a',b'\in W\) and \(W\) is normal in \(G\), we have \(u\in W\).
By \Lem{criterion}, \(u\) is strong in \(G\). Also,
\(\widehat u^{\,p}=(1+U)^p=1\), since \(U^2=0\) and the
characteristic is \(p\). By \Lem{quotient}, we have \(u^p=1\).
If \(u\ne1\), then \(u\) is a strong element of order \(p\)
in \(W\), contrary to the choice of \(W\). Hence \(u=1\).
Now \eqref{twoforms} gives \(ATB+BTA=0\), as required.
\end{proof}

\subsection{A commutator in two subspaces}
In order to apply \Lem{unpaired} to the proof of \Thm{strong},
we shall find two subspaces \(M_\alpha,M_\beta\) and elements
\(C\in M_\alpha\), \(D\in M_\beta\) such that the difference
\(DC-CD\) is nonzero and belongs to both subspaces. The two
inclusions will enable us to apply \eqref{interchange} twice.

By \Lem{square}, \(z\in W\) has order \(p\). Our assumption
on \(W\) implies that \(z\) is not strong in \(G\).
Every difference of a conjugate of \(z\) has square zero. Hence
\Lem{criterion} yields \(c_1,y\in z^G\) such that, writing
\(C=D_{c_1}\) and \(Y=D_y\), we have \(CYC\ne0\).
Put \(t_0=c_1^y\) and \(T_0=D_{t_0}\). Since \(C\) and \(Y\)
each belong to a subspace of the form \(M_g\), the identity
\(ABAB=0\) of \Thm{repeated}\textup{(2)} gives \(CYCY=YCYC=0\). Since \(C^2=Y^2=0\), we obtain
\begin{equation}\label{anticommute}
 T_0=(1-Y)C(1+Y),\qquad T_0C=CYC=-CT_0 .
\end{equation}
Indeed, \(T_0C=CYC-YCYC\) and \(CT_0=-CYC-CYCY\).

Choose \(\alpha,\beta\in G\) so that \(c_1=z^\alpha\) and
\(t_0=z^\beta\). In \Lem{quotient} take
\[
 u=(t_0-1)(c_1-1),\qquad
 v_1=(t_0-1)(c_1-1)+(c_1-1)(t_0-1)
\]
in \(\Fp G\), and include the entries of \(\mathcal A_0^\alpha\) and
\(\mathcal A_0^\beta\) in the prescribed finite set. By
\eqref{anticommute}, the image of \(u\) is nonzero while that of
\(v_1\) is zero. We obtain a single \(V\in\mathcal E_W(F)\) and
\(v\in V\) such that
\begin{equation}\label{vectors}
 d_0=v(t_0-1),\qquad
 b_0=d_0(c_1-1)=-v(c_1-1)(t_0-1)\ne0 .
\end{equation}
In group notation \(d_0=[v,t_0]\) and \(b_0=[d_0,c_1]\ne1\).
Here the equality of the two expressions for \(b_0\) follows
from \(Vv_1=0\), and the inequality follows from the choice
of \(v\) with \(vu\ne0\). Thus only the relation \(Vv_1=0\)
is needed, although the ideal \(\mathcal I_W\) need not annihilate
\(V\).

Put \(D=D_{d_0}\) and \(P_0=D_{b_0}\). The two expressions for
\(b_0\) in \eqref{vectors} show that it belongs to both
\(V(c_1-1)\) and \(V(t_0-1)\). Also \(d_0\in V(t_0-1)\).
Apply \Lem{return} first to \(\mathcal A_0^\alpha\) and then
to \(\mathcal A_0^\beta\). It follows that \(b_0\in H^\alpha\cap H^\beta\)
and \(d_0\in H^\beta\). Although \(b_0\) acts trivially on \(V\)
itself, \(D_{b_0}\ne0\) in \(R\) because \(1\ne b_0\in W\) and
\Lem{quotient} gives faithfulness on \(W\). Hence
\begin{equation}\label{both}
 C\in M_\alpha,\qquad D\in M_\beta,\qquad
       0\ne P_0\in M_\alpha\cap M_\beta .
\end{equation}
In particular,
\(P_0C=CP_0=P_0D=DP_0=0\). Since \(d_0c_1=c_1d_0b_0\), we have
\begin{equation}\label{bracket}
 DC-CD=(1+C)(1+D)P_0=P_0 .
\end{equation}

\begin{proof}[Proof of \Thm{strong}]
For any \(g\in G\) put \(T=P_0^g\in M_{\alpha g}\).
Use \eqref{interchange} with \(P_0,D\in M_\beta\) and then with
\(P_0,C\in M_\alpha\). By \eqref{bracket} and \eqref{both},
\[
 P_0 T P_0=P_0 T D C-P_0 T C D
           =-D T P_0 C+C T P_0 D=0.
\]
Thus \(P_0P_0^gP_0=0\) for all \(g\in G\), and \(P_0^2=0\).
For any \(x,y\in G\) we therefore have
\[
 (P_0^x)^2=0,\qquad
 P_0^xP_0^yP_0^x=(P_0P_0^{yx^{-1}}P_0)^x=0.
\]
Since \(P_0^x=D_{b_0^x}\), it follows from \Lem{criterion} that
\(b_0\) is strong in \(G\). On the other hand, \(b_0\) is a
nonidentity element of the elementary abelian group \(V\le W\)
and thus has order \(p\). This contradicts the choice of \(W\)
and completes the proof of \Thm{strong}.
\end{proof}

\begin{remark}
In characteristic two, setting \(A=B\) in \eqref{interchange}
gives no information about \(ATA\). The two memberships of
\(P_0\) in \eqref{both} allow us to use that identity with two
different pairs. This is why the argument needs no division by two.
\end{remark}

For instance, for \(q=8\) we have \(k=3\). Thus the construction
in \Lem{interval} stops after at most two steps. A separate
argument is needed to bound the number of generators in
\Thm{detect}.

\section{Groups of prime-power exponent}\label{primecase}

\begin{theorem}\label{transfer}
For every prime power \(q=p^e\), there exists a positive integer
\(s(q)\) with the following property. If \(G\) is a group of exponent
dividing \(q\) and every \(s(q)\)-generator subgroup of \(G\) is
finite, then every nontrivial normal subgroup of \(G\) contains an
element of order \(p\) which is strong in \(G\). Moreover, \(s(q)\)
can be computed from \(q\).
\end{theorem}
\begin{proof}
Expand the language of groups by a unary predicate \(W\). Let
\(T_q\) consist of the group axioms, the axioms saying that \(W\)
is a nontrivial normal subgroup, and the identities in
\(\bigcup_{m\ge1}\Sigma_{m,q}\). By \Lem{basislemma}, the
underlying group of each model of \(T_q\) is locally finite of
exponent dividing \(q\). Thus \Thm{strong} implies that \(T_q\)
entails the sentence \(\theta_p\)
\[
  \exists x\,\bigl(W(x)\ \land\ x\ne1\ \land\ x^p=1
                     \land\ \operatorname{Strong}(x)\bigr).
\]
Here \(\operatorname{Strong}(x)\) abbreviates a first-order formula.
By the commutator criterion in \Sec{structure}, it suffices to
require, for all \(g,h\), that all commutators of weight three
in \(x,x^g\) and of weight four in \(x,x^g,x^h\) be trivial.

By the completeness theorem for first-order logic, this sentence
has a formal proof from \(T_q\). Let \(T_{q,n}\) consist of the
group and predicate axioms together with
\(\Sigma_{1,q},\ldots,\Sigma_{n,q}\). In a fixed effective proof
system with a finite alphabet, put
\begin{equation}\label{height}
 s(q)=\min\{n\ge1\mid
 \theta_p\text{ has a proof from }T_{q,n}
 \text{ of length at most }n\}.
\end{equation}
This minimum exists since a proof uses only finitely many axioms.
For each \(n\) we can compute \(T_{q,n}\) by \Sec{reduction} and
check all strings of length at most \(n\), so \(s(q)\) is computable.
In a group satisfying the hypotheses of the theorem, every
\(m\)-generator subgroup with \(m\le s(q)\) is finite of exponent
dividing \(q\). Hence \Lem{basislemma} gives all the identities
in \(\Sigma_{1,q},\ldots,\Sigma_{s(q),q}\).
Interpreting \(W\) as any nontrivial normal subgroup now gives
the assertion.
\end{proof}

For a prime \(p\) and a positive integer \(e\), let \(N(p,e)\)
denote the least positive integer \(n\) such that \(r(S)\le n\)
for every infinite finitely generated simple group \(S\) of exponent
dividing \(p^e\). We put \(N(p,e)=\infty\) if no such integer exists.
In particular, if there are no such groups, then \(N(p,e)=1\).

\begin{corollary}\label{primebound}
For every prime \(p\) and every positive integer \(e\), we have
\(N(p,e)\le s(p^e)\). In particular, \(N(2,3)<\infty\).
\end{corollary}
\begin{proof}
If such a group \(S\) had \(r(S)>s(p^e)\), \Thm{transfer} with
\(G=W=S\) would give a strong element of order \(p\). As observed
after \Thm{strong}, this contradicts the theorem of Hadjievangelou
and Traustason~\cite[Theorem~1.2]{ht}.
\end{proof}

\section{Simple groups with elements of distinct prime orders}\label{mixed}

In view of \Prop{equiv} and \Cor{primebound}, it remains to
consider infinite finitely generated simple groups containing
elements of two distinct prime orders. In this section we obtain
a bound for \(r(S)\) for these groups independently of \Thm{strong}.

Throughout this section, let \(d\ge2\) be a fixed integer and put
\begin{equation}\label{params}
 \begin{split}
 M&=\max\{2,B(2,d)\},\qquad k=\lfloor\log_2 M\rfloor,\\
 h&=(k+1)2^k-1,\qquad t=\binom{M+1}{2},\\
 m_0&=M+(t-1)(M-1)+2.
 \end{split}
\end{equation}
We shall construct a finite subgroup and use a normal series in
it whose factors alternate between two types. The next three
lemmas give the series and a way of passing through each type of
factor while retaining a nonidentity element.

\subsection{A normal series in a finite group}
\begin{lemma}\label{series}
Every finite group \(F\) of exponent dividing \(d\) admits a series
\begin{equation}\label{seriesdisplay}
 F=F_0\ge B_0\ge F_1\ge B_1\ge\cdots\ge B_{h-1}\ge F_h=1
\end{equation}
all of whose terms are normal in \(F\). For each \(0\le i<h\),
\(F_i/B_i\) is a direct product of nonabelian simple groups of orders
at most \(M\), and \(B_i/F_{i+1}\) is nilpotent. Trivial factors
are allowed.
\end{lemma}
\begin{proof}
Whenever \(\gp{x,x^y}\) is soluble for \(x,y\in F\), its order
is at most \(M\), so its Fitting height is at most \(k\). The
generalized Fitting height of \(F\) is therefore at most \(h\)
by Detomi and Shumyatsky~\cite[Theorem~1.3 and the bound following
it]{ds}.

Write \(\Fit(D)\) and \(F^*(D)\) for the Fitting and generalized
Fitting subgroups of a finite group \(D\). Starting with \(F_h=1\),
define \(B_i\) and \(F_i\) for \(i=h-1,\ldots,0\) by
\[
 B_i/F_{i+1}=\Fit(F/F_{i+1}),\qquad
 F_i/F_{i+1}=F^*(F/F_{i+1}).
\]
All these terms are characteristic in \(F\), and the height bound
gives \(F_0=F\). Each \(B_i/F_{i+1}\) is nilpotent.

For \(D=F/F_{i+1}\), the quotient
\(F_i/B_i\cong F^*(D)/\Fit(D)\) is generated by the images of
the components of \(D\). Distinct components commute and each
meets \(\Fit(D)\) in its center~\cite[Chap.~11, Sec.~31]{asch}.
Their images are therefore commuting nonabelian simple groups.
Each intersects the product of the others in a subgroup of its
trivial center, so the product is direct. By the theorem of
Guralnick and Kantor~\cite[Theorem~I]{gu}, each has two generators and exponent
dividing \(d\), so its order is at most \(M\).
\end{proof}

\subsection{Homomorphisms into groups of bounded order}
The finite group \(F\) in \eqref{seriesdisplay} will be chosen
only after the elements used in the descent have been constructed.
Accordingly, the following lemma applies to every choice of \(F\)
containing a specified set of elements.

\begin{lemma}\label{small}
Let \(S\) be an infinite simple group of exponent dividing \(d\)
and let \(1\ne a\in S\). There exist a subset \(Y\) of \(S\) with
\(|Y|\le m_0\) and an element \(1\ne b\in\gp{a,Y}\) with the
following property. If \(\gp{a,Y}\le F\le S\) and
\(a\in T\trianglelefteq F\), then \(b\in T\) and
\[
 \varphi(b)=1\quad\text{for every homomorphism }\varphi:T\to D
                         \text{ with }|D|\le M.
\]
\end{lemma}
\begin{proof}
The conjugacy class \(a^S\) is infinite, since otherwise conjugation
would embed the infinite simple group \(S\) in a finite symmetric
group. Choose \(M+1\) distinct conjugates \(a_1=a,a_2,\ldots,a_{M+1}\),
and put the \(M\) conjugating elements for \(a_2,\ldots,a_{M+1}\)
in \(Y\). List the differences \(a_i^{-1}a_j\), \(i<j\), as
\(y_1,\ldots,y_t\). All are nontrivial. Under any homomorphism
from a subgroup containing the \(a_i\) to a group of order at
most \(M\), at least two \(a_i\) have the same image, so at least
one \(y_j\) has trivial image.

Start with \(x=y_1\). For \(j=2,\ldots,t\), put \(y=y_j\) and
choose a shortest word \(z\) in the alphabet
\(a^S\cup(a^{-1})^S\) such that \([x,y^z]\ne1\), allowing the
empty word. Such a word exists since
\(\gp{y^S}=\gp{a^S}=S\) and \(Z(S)=1\). Write \(z=uv\), where
\(v\) consists of the last \(\min\{|z|,M\}\) letters. Adjoin to
\(Y\) the conjugating elements for the letters of \(v\) and,
if \(u\) is nonempty, the single element represented by \(u\).
Replace \(x\) by
\begin{equation}\label{failure}
                         [x,(y^u)^v]
\end{equation}
and stop if \(|v|=M\). Let \(b\) be the final \(x\). Thus
\(1\ne b\in\gp{a,Y}\). There are at most \(t-1\) steps. Each
adds at most \(M-1\) elements, except that the last may add
\(M+1\). Hence \(|Y|\le M+(t-1)(M-1)+2=m_0\).

Take \(F,T,\varphi\) as in the statement. All \(a_i\) and all
letters of each \(v\) lie in \(T\). Although \(u\) need only
belong to \(F\), normality gives \(y^u\in T\). Thus every successive
\(x\) belongs to \(T\).

Suppose that \(\varphi(b)\ne1\). Then every preceding \(x\)
also has nontrivial image. No step can have \(|v|=M\), for then
two of the \(M+1\) prefixes of \(v\) would have the same image.
Deleting the intervening letters gives a shorter word \(v'\)
with \(\varphi(v')=\varphi(v)\). By the minimality of \(z\),
\([x,(y^u)^{v'}]=1\), so \eqref{failure} would have trivial image.
Consequently all \(u\) were empty and all \(t\) differences were
used. Since every successive \(x\) has nontrivial image, so does
each \(y_j\), a contradiction.
\end{proof}

\subsection{Passing through a nilpotent factor}
In a finite nilpotent group, two elements of \(p\)-power order
generate a \(p\)-group. We use the next lemma to produce an
element that must vanish in such a factor.

\begin{lemma}\label{switch}
Let \(S\) be an infinite simple group containing elements of two
distinct prime orders. Suppose that all its three-generator subgroups
are finite. Then for every element \(x\in S\) of prime order \(p\)
there exists \(g\in S\) such that \(\gp{x,x^g}\) contains an
element of prime order different from \(p\).
\end{lemma}
\begin{proof}
For the given prime \(p\), put
\[
 U=\{u\in S\mid\gp{u,u^g}\text{ is a }p\text{-group for all }g\in S\}.
\]
For \(u,v\in U\) and \(g\in S\), the group \(D=\gp{u,v,g}\) is
finite. By the Baer--Suzuki theorem in its classical form
\cite{gm}, both \(u\) and \(v\) belong to the largest normal
\(p\)-subgroup \(O_p(D)\) of \(D\). Thus
\(\gp{uv^{-1},(uv^{-1})^g}\le O_p(D)\). As \(g\) was arbitrary,
\(uv^{-1}\in U\). Hence \(U\) is a subgroup, and it is invariant
under conjugation. Taking \(g=1\) in its definition shows that
\(U\) contains only elements of \(p\)-power order. Therefore
\(U\ne S\), so \(U=1\) by simplicity. In particular, for some
\(g\) the finite group \(\gp{x,x^g}\) is not a \(p\)-group.
Cauchy's theorem gives the required element.
\end{proof}

\begin{theorem}\label{mixedbound}
Let \(S\) be an infinite finitely generated simple group of exponent
dividing \(d\) containing elements of two distinct prime orders. Then
\[
                r(S)\le C(d)=\max\{3,\,1+h(m_0+1)\}.
\]
\end{theorem}
\begin{proof}
Suppose that \(r(S)>C(d)\). Starting with \(1\ne a_0\in S\),
construct \(a_1,\ldots,a_h\) as follows. Given \(a_i\ne1\), take
\(Y_i\) and \(b_i\) as in \Lem{small} for \(a=a_i\). Choose a
power \(x_i\) of \(b_i\) of prime order \(p_i\). Since all
three-generator subgroups of \(S\) are finite, \Lem{switch}
gives \(g_i\in S\) such that \(\gp{x_i,x_i^{g_i}}\) contains
an element \(a_{i+1}\) of prime order different from \(p_i\).

Put
\[
      F=\left\langle a_0,\ \bigcup_{i=0}^{h-1}Y_i,\,
                       g_0,\ldots,g_{h-1}\right\rangle .
\]
By construction \(F\) contains all the \(a_i,b_i,x_i\).
It is finite since it has at most \(1+h(m_0+1)\) generators.
Take the normal series \eqref{seriesdisplay} given by \Lem{series}.

We have \(a_0\in F_0\). If \(a_i\in F_i\) for \(i<h\), apply
\Lem{small} with \(T=F_i\) to the projections of \(F_i\) onto
the simple factors of \(F_i/B_i\). They all kill \(b_i\), so
\(b_i\in B_i\). Hence \(x_i,x_i^{g_i}\in B_i\), and their images
in the nilpotent group \(B_i/F_{i+1}\) generate a \(p_i\)-group.
The image of \(a_{i+1}\) is therefore trivial, giving
\(a_{i+1}\in F_{i+1}\). This yields \(1\ne a_h\in F_h=1\),
a contradiction.
\end{proof}

\section{Proofs of the main results}\label{finish}

\begin{proof}[Proof of \Thm{detect}]
Take \(r(1)=1\). For \(d>1\), write \(p^e\parallel d\) if
\(p^e\) divides \(d\) but \(p^{e+1}\) does not, where \(p\) is
prime and \(e\ge1\). Put
\begin{equation}\label{finalbound}
          r(d)=\max\bigl(\{C(d)\}\cup
                         \{s(p^e)\mid p^e\parallel d\}\bigr).
\end{equation}
This number is computable by \Thm{transfer}, \eqref{params}
and \Thm{mixedbound}.

By \Prop{equiv}, it suffices to consider an infinite finitely
generated simple group \(S\) of exponent dividing \(d\).
If \(S\) contains elements of two distinct prime orders, then
\(r(S)\le C(d)\) by \Thm{mixedbound}. Otherwise there is a
unique prime \(p\) occurring as an element order in \(S\).
Every element has \(p\)-power order, since each prime divisor of
its order occurs as the order of one of its powers. Thus for
\(p^e\parallel d\) we have \(r(S)\le N(p,e)\le s(p^e)\) by
\Cor{primebound}.
\end{proof}

\begin{proof}[Proof of \Thm{main}]
Compute \(m=r(d)\) and construct \(\Sigma_{m,d}\) by the
algorithm in \Sec{reduction}. By \Thm{detect} and \Prop{equiv},
this finite set of identities is an equational basis for \(\R_d\).
\end{proof}

\section{Conclusion}\label{sec:summary}

We have shown that, for every positive integer \(d\), the variety
\(\R_d\) is finitely based and that a finite equational basis for
\(\R_d\) can be found algorithmically. This answers
Problem~\ref{problem:basis} of Gupta and Krasilnikov. Since every
locally finite variety of groups is contained in some \(\R_d\),
it follows that no group variety is inherently nonfinitely based.
Thus Sapir's conjecture holds and the answer to
Problem~\ref{problem:group} of Freese, McNulty, and Nation is negative.

We conclude by observing that the finite basis assertion for
\(\R_d\) also holds when the groups in \(\R_d\) are considered
as semigroups. Indeed, let \(d\ge2\). In any semigroup satisfying
the identities
\[
                       x^dy\approx y,\qquad yx^d\approx y,
\]
each \(d\)-th power is a two-sided identity. Consequently, all
\(d\)-th powers coincide and \(x^{d-1}\) is the inverse of \(x\).
Moreover, the subsemigroup generated by any nonempty subset
coincides with the subgroup generated by this subset. Thus local
finiteness has the same meaning in the two languages in this case.

In the identities \eqref{schreier}, with \(m=r(d)\), replace
the identity constant by \(x_1^d\). Since the words \(t_h\)
contain no inverses, this gives semigroup identities. Together
with the two displayed identities they form a finite
equational basis for \(\R_d\) relative to the associative law.
For \(d=1\), the single identity \(x\approx y\) suffices.

\subsection*{Acknowledgment}
The authors acknowledge the use of AI tools
for exploratory discussions, assistance with developing and checking
proofs, and drafting and revising the text.
The authors take full responsibility for the content of this paper.

\end{document}